\documentclass[11pt, a4paper]{amsart}

\usepackage{amsfonts,amsmath,amssymb, amscd}
\usepackage[all]{xy}
\usepackage{mathrsfs}
\usepackage{color}
\newcommand{\tc}[1]{\textcolor{black}{#1}}

\newtheorem{theorem}{Theorem}[section]
\newtheorem{lemma}[theorem]{Lemma}
\newtheorem{prop}[theorem]{Proposition}
\newtheorem{corollary}[theorem]{Corollary}

\newtheorem*{fact}{Fact}

\theoremstyle{definition}
\newtheorem{definition}[theorem]{Definition}
\newtheorem{rem}[theorem]{Remark}

\newtheorem{example}[theorem]{Example}
\newtheorem{problem}[theorem]{Problem}
\newtheorem{convention}[theorem]{Convention}

\newcommand\pf{\begin{proof}}
\newcommand\epf{\end{proof}}

\newcommand{\op}{\operatorname}
\newcommand{\rd}{\mathrm{rd}}

\numberwithin{equation}{section}

\title[Triviality of equivariant formal superschemes]
{Triviality of equivariant formal superschemes}

\author[K.~Egami]{Kensuku Egami}
\address{Kensuku Egami,
Graduate School of Pure and Applied Sciences, 
University of Tsukuba, Ibaraki 305-8571, Japan}
\email{gmknsk@gmail.com}

\author[A.~Masuoka]{Akira Masuoka}
\address{Akira Masuoka,
Department of Mathematics, 
University of Tsukuba, 
Ibaraki 305-8571, Japan}
\email{akira@math.tsukuba.ac.jp}

\begin{document}

\begin{abstract}
We study equivariant formal superschemes over a field $\Bbbk$ of characteristic $\ne 2$, which capture the infinitesimal behavior 
of equivariant supermanifolds. 
It is shown that if $\Bbbk$ is an algebraically closed field of characteristic zero, every formal superscheme $\mathfrak{X}$ on which 
a formal supergroup $\mathfrak{G}$ acts freely trivializes in the sense that there is a $\mathfrak{G}$-equivariant isomorphism $\mathfrak{X}\simeq 
\mathfrak{X}/\mathfrak{G}\times \mathfrak{G}$ over $\mathfrak{X}/\mathfrak{G}$. In fact, the main theorem proves this conclusion under the less
restrictive situation where $\Bbbk$ may be arbitrary, and $\mathfrak{X}$ (resp., $\mathfrak{G}$) is assumed to be pointed (resp., pointed and smooth). 
It is known that there is an equivalence between the category of formal superschemes and the category of cocommutative super-coalgebras. 
Essential arguments take place in the latter category, and the obtained results are translated into the language of the former. 
\end{abstract}

\maketitle




\section{Introduction}\label{sec:int}
Throughout the paper, we work over a field $\Bbbk$ such that $\operatorname{char}\Bbbk \ne 2$. 
The unadorned $\otimes$ denotes the tensor product over $\Bbbk$, and linear objects (e.g., vector space, algebra or their super-extension) are those over $\Bbbk$.

\subsection{Basic set-up}
Let 
\[
\mathsf{SMod}_{\Bbbk}=(\mathsf{SMod}_{\Bbbk},\otimes,\Bbbk)
\]
denote the symmetric monoidal category of \emph{super-vector spaces}, which are by definition 
vector spaces $V=V_{\bar{0}}\oplus V_{\bar{1}}$ thus
graded by the group $\mathbb{Z}/(2)=\{ \bar{0},\bar{1}\}$ of order $2$. The symmetry of this category is the so-called
\emph{supersymmetry}
\begin{equation}\label{ESUSY}
c_{V,W}: V \otimes W \xrightarrow{\simeq} W \otimes V,
\quad c_{V,W}(v\otimes w)=(-1)^{(\deg v)(\deg w)}w\otimes v,
\end{equation}
where $V$ and $W$ are super-vector spaces, and $v$ and $w$ are their homogeneous elements. 
(Co)algebras and Hopf algebras in $\mathsf{SMod}_{\Bbbk}$
are called \emph{super}(\emph{co})\emph{algebras} and \emph{Hopf superalgebras}, respectively. They are said to be (\emph{co})\emph{commutative}, 
if the (co)products, composed with the supersymmetry, remain unchanged. 

Roughly speaking, superalgebra discusses these super-objects, whereas supergeometry discusses spaces equipped with sheaves 
of commutative superalgebras. 
Infinitesimal behavior are captured by linear (super-)objects, just as in the ordinary geometry. 
One of such objects is cocommutative super-coalgebras. 

\begin{convention}\label{Convention}
In what follows, all super-coalgebras and Hopf superalgebras are assumed to be cocommutative. 
Dually, superalgebras are assumed to be commutative. 
\end{convention}

We discuss actions by Hopf superalgebras or by relevant group-objects; they will be supposed to be on the right. 

\subsection{Motivation}\label{subsec:motiv}
Let $X$ be a  supermanifold (smooth over $\mathbb{R}$, or analytic over a complete field) with structure sheaf $\mathcal{O}_X$; see,
e.g., \cite{CCF}, \cite{DM}.
We define the \emph{tangent super-coalgebra} $\operatorname{Tan}X$ 
of $X$ (cf.\! \cite[Introduction]{T1}) to be the direct sum
\[
\operatorname{Tan}X:=\bigoplus_{x\in X}(\mathcal{O}_{X,x})^{\circ}
\]
of the dual coalgebras $(\mathcal{O}_{X,x})^{\circ}$ of the stalks $\mathcal{O}_{X,x}$ at all points $x \in X$; this coincides with Kostant's 
$A(x)^*$ \cite[p.201]{Kostant} if $X$ is a real smooth supermanifold with Hausdorff and 2nd countable underlying space. 
In general, $\operatorname{Tan}X$ is a super-coalgebra.
Let $G$ be a super Lie group. Then $\operatorname{Tan}G$ is naturally a Hopf superalgebra. Moreover, if $G$ acts on $X$ (on the right), then 
accordingly, $\operatorname{Tan}G$ acts on $\operatorname{Tan}X$ (on the right). 
Very recently, the second-named author \cite{M4} studied principal bundles in the supersymmetric context, and showed under `some assumptions' that given a
$G$-equivariant supermanifold $X$, a quotient supermanifold $X/G$ (with expected properties) exists, and $X$ locally trivializes, i.e., it is locally, $G$-equivariantly isomorphic 
to $U \times G$, where $U$ ranges over some open covering of $X/G$. 
One of the assumptions is: \emph{the natural morphism $X \times G \to X\times X$ given by the projection $X \times G \to X$ and the action $X \times G \to X$ is immersive}. This is precisely translated into: \emph{the $\operatorname{Tan}G$-action on $\operatorname{Tan}X$ is free}; see Theorem \ref{Tcosmash} for the precise meaning. A motivation of the present work is to answer:

\begin{problem}
What happens infinitesimally, when $G$ acts on $X$ so that the above natural morphism $X \times G \to X \times X$ is immersive?
\end{problem}

\subsection{Main results}\label{subsec:Main}
Our answer is: \emph{$\operatorname{Tan}X$ globally trivializes}. This will be re-stated in the geometric language of \emph{formal superschemes};
these are a direct generalization of the notion of \emph{formal schemes} defined (and studied) by Takeuchi \cite{T2}. 
A \emph{formal superscheme} may be defined to be a super $\Bbbk$-functor, i.e., a set-valued functor defined 
on the category of superalgebras, which is in the form $\operatorname{Sp}^*(C)$, where $C$ is a super-coalgebra. 
Here, $\operatorname{Sp}^*(C)$ assigns to each superalgebra $R$, the set 
\[
\operatorname{Gpl}_R(C \otimes R):= \{\, g \in (C\otimes R)_{\bar{0}}\mid \Delta_R(g)=g \otimes_R g,\ \varepsilon_R(g)=1_R\, \}
\]
of all even grouplike elements of the $R$-super-coalgebra $(C\otimes R, \Delta_R, \varepsilon_R)$. 
This super $\Bbbk$-functor is a faisceau (i.e., a sheaf in the fppf topology). 
The assignment $C \mapsto \operatorname{Sp}^*(C)$ gives rise to
a category equivalence from the category of super-coalgebras to the category of formal superschemes. The former category has the finite direct product
(given by $\otimes$), and the latter does, as well. Therefore, they both have group-objects, and the actions by those objects are naturally defined.
Group-objects in the former category are precisely Hopf superalgebras, whereas those in the latter category are called \emph{formal supergroups}. 
The above category equivalence preserves the direct product, so that there are induced equivalences of categories between the group-objects,  
as well as between the equivariant objects, in the respective categories.

Formal superschemes and formal supergroups (over a field) have been studied by the recent articles \cite{MT}, \cite{ST}. 

\begin{lemma}\label{LX/G}
Suppose that a formal supergroup $\mathfrak{G}$ acts on a formal superscheme $\mathfrak{X}$. Then we have a formal superscheme
$\mathfrak{X}/\mathfrak{G}$ which is characterized by the co-equalizer diagram
\[
\mathfrak{X}\times \mathfrak{G}\rightrightarrows \mathfrak{X}\to \mathfrak{X}/\mathfrak{G}
\]
of formal superschemes, where the paired arrows indicate the projection and the action. 
\end{lemma}

We say that a formal scheme is \emph{smooth} or \emph{pointed}, if the corresponding super-coalgebra has the property; see Definition \ref{Dproperty}. 

Here is our main theorem.

\begin{theorem}\label{TMain}
Suppose that a formal supergroup $\mathfrak{G}$ acts on a formal superscheme $\mathfrak{X}$ freely in the sense
 that for every superalgebra $R$, the $\mathfrak{G}(R)$-action on $\mathfrak{X}(R)$ is free, i.e., the map
\begin{equation}\label{Eact}
\mathfrak{X}(R) \times \mathfrak{G}(R)\to \mathfrak{X}(R) \times\mathfrak{X}(R),\quad (x,g) \mapsto (x,xg)
\end{equation}
is injective. Assume
\begin{itemize}
\item[(i)] $\mathfrak{G}$ is smooth, and
\item[(ii)] $\mathfrak{G}$ and $\mathfrak{X}$ are pointed.
\end{itemize}
Then  $\mathfrak{X}$ trivializes in the sense that there is a $\mathfrak{G}$-equivariant isomorphism
\begin{equation}\label{EXG}
\mathfrak{X}\xrightarrow{\simeq}
\mathfrak{X}/\mathfrak{G}\times \mathfrak{G}
\end{equation}
which is compatible with the natural morphisms to $\mathfrak{X}/\mathfrak{G}$. It follows that $\mathfrak{X}/\mathfrak{G}$ is smooth if and only if 
$\mathfrak{X}$ is. 
\end{theorem}

\begin{example}\label{Example}
Suppose that $\mathfrak{X}$ is a formal supergroup, and $\mathfrak{G}$ is a formal subgroup (i.e., a formal superscheme which is a sub-group-valued functor) of $\mathfrak{X}$. 
Then $\mathfrak{G}$ acts freely on $\mathfrak{X}$ by the right multiplication, whence the above results can apply to these $\mathfrak{X}$ and $\mathfrak{G}$. 
The article \cite{MT} determines the structure of the associated $\mathfrak{X}/\mathfrak{G}$ without assuming (i), (ii) of Theorem \ref{TMain}. 
\end{example}

\begin{rem}\label{Rint}
Here are two remarks on Theorem \ref{TMain}.
\begin{itemize}
\item[(1)] 
The assumption (i) is satisfied if $\operatorname{char}\Bbbk =0$ (see Proposition \ref{PJsmooth}), whereas (ii) is satisfied if $\Bbbk$ is algebraically closed.
Therefore, $\mathfrak{X}$ trivializes if $\Bbbk$ is an algebraically closed field of characteristic zero.
\item[(2)]
Recall from Section \ref{subsec:motiv} the motivational situation where $G$ is a super Lie group and $X$ is a $G$-equivariant supermanifold
such that the natural morphism $X \times G \to X \times X$ is immersive. 
Accordingly, the formal supergroup $\operatorname{Sp}^*(\operatorname{Tan}(G))$ acts freely on the formal superscheme 
$\operatorname{Sp}^*(\operatorname{Tan}(X))$. Moreover, these objects satisfy assumptions (i) and (ii), since one sees
that in general, the tangent super-coalgebra of a supermanifold is smooth and pointed. 
By the above theorem we can conclude that $\operatorname{Sp}^*(\operatorname{Tan}(X))$ \emph{globally} trivializes; see the beginning of
this subsection. 
\end{itemize}
\end{rem}

\subsection{Contents of the paper}
Lemma \ref{LX/G} and Theorem \ref{TMain} above are reformulated
by Lemma \ref{LC/J} and Theorem \ref{Tcosmash}, respectively, in terms of super-coalgebras on which a Hopf superalgebras. 
It is these reformulated results that we actually prove. 
Nevertheless, we formulate the main results, as above, in terms of equivariant formal superschemes for the following reason. 
It is known (see \cite{BCF}) that every supermanifold $X$ gives rise to a functor $X_{(\ )}$ which associates to every super Weil algebra
(i.e., finite-dimensional local augmented superalgebra) $A$, a so-called $A_0$-manifold $X_A$. Moreover, 
$X \mapsto X_{(\ )}$ gives
a fully faithful functor, called the \emph{Shvarts embedding} (\cite[Theorem 4.5]{BCF}), from the category of supermanifolds to the functor category
$[[\mathbf{SWA}, \mathbf{\mathcal{A}_0}\mathbf{Man}]]$ defined by \cite[Definition 4.3]{BCF}. 
One sees easily that $X_A=\operatorname{Sp}^*(\operatorname{Tan}X)(A)$ as sets. 
The authors formulate the main results as above, expecting that they would connect to the just-reviewed functor-of-points approach to supermanifolds. 
Indeed, using the approach,
Gavarini \cite{Ga} re-proved the renowned category equivalence between super Lie groups and Harish-Candra pairs, essentially discussing formal supergroups. 

In most part of the following Sections \ref{sec:supercoalg} and \ref{sec:Hopf}, we discuss super-coalgebras and Hopf superalgebras. 

Section \ref{sec:supercoalg} discusses super-coalgebras; it consists of preliminary Section \ref{subsec:prelim}
and Section \ref{subsec:smooth} discussing smoothness. 
As is well known, a super-coalgebra
$C$ is a directed union of finite-dimensional sub-super-coalgebras, whence it has dual properties of those which finite-dimensional superalgebras
have. For example, it has the irreducible decomposition \eqref{EID}, i.e., it decomposes into a direct sum of irreducible sub-super-coalgebras; this
is dual to the fact that every finite-dimensional superalgebra uniquely decomposes into a direct product of local superalgebras. 
The decomposition makes theory of super-coalgebras sharper than would be expected to be merely dual to theory of superalgebras. 
The notion of smooth superalgebras and the well-known characterization of those superalgebras 
by vanishing of the symmetric 2nd Hochschild cohomology (see, e.g., \cite[Section 9.3.1]{W}) 
are dualized to super-coalgebras; see Proposition \ref{Pcoh} for the dualized characterization. 
It is also shown (see Proposition \ref{Psmo} (3))
that a pointed irreducible super-coalgebra is smooth if and only if it is of super Birkhoff-Witt type; this 
result is likely new even for ordinary coalgebras. 

Section \ref{sec:Hopf}, which consists of three subsections, discusses Hopf superalgebras and their action. 
Section \ref{subsec:eqsmooth} discusses \emph{equivariant smoothness} \cite{M1}. 
Let $J$ be a Hopf superalgebra. 
The category $\mathsf{SMod}_J$ of right $J$-supermodules naturally form a symmetric monoidal category, whence 
the notion of smoothness is generalized to cocommutative coalgebras in the category; if such a coalgebra in $\mathsf{SMod}_J$
satisfies the generalized (or categorical) smoothness condition, it is said to be $J$-\emph{smooth}. 
Notice that the $J$ itself 
is such a coalgebra in the category. 
It is proved by Proposition \ref{PJsmooth} that the following are equivalent: (a)~$J$ is smooth as a super-coalgebra; (b)~$J$ is $J$-smooth; 
(c)~the largest purely even, irreducible Hopf sub-superalgebra of $J$ is of Birkhoff-Witt type; the result is dual to the characterization
\cite[Theorems 1.2, 1.3]{EMS} of smooth commutative Hopf algebras. 
In Section \ref{subsec:cosmash}, 
the proven proposition is used to prove Theorem \ref{Tcosmash}, a reformulation of the Main Theorem \ref{TMain}. 
The reformulated theorem is regarded as giving a class of trivial \emph{Hopf-Galois co-extensions}; such co-extensions
are a dual notion of Hopf-Galois extensions,
and they have been studied by D\u{a}sc\u{a}lescu et al. \cite{DR} and others; see Remark \ref{Rcoext2}. 
The final Section \ref{subsec:suppl} is devoted to proving a supplemental result, 
Proposition \ref{Pcosres}; it is motivated by the trivialization lifting property of super principal bundles which is discussed by
\cite{M4}; see Remark \ref{Rfin}. 


\section{Super-coalgebras}\label{sec:supercoalg}

\subsection{Preliminaries}\label{subsec:prelim}
Given a super-coalgebra or Hopf superalgebra $C$, we let  
\[
\Delta : C \to C\otimes C,\ \Delta(c)=c_{(1)}\otimes c_{(2)}\ \, \text{and}\ \, \varepsilon : C \to \Bbbk
\]
denote its coproduct and counit. 

Let $C$ be a non-zero super-coalgebra. 
This is simple, regarded as an ordinary coalgebra with the $\mathbb{Z}/(2)$-grading forgotten, if and only if $C$ is isomorphic to the dual coalgebra $\ell^*$ of some finite field extension $\ell/\Bbbk$. 
The (necessarily, direct) sum of all simple sub-coalgebras of $C$ is denoted by $\op{Corad} C$, called the \emph{coradical} of $C$; 
this is purely even, or $\op{Corad} C\subset C_{\bar{0}}$ in notation.

\begin{definition}\label{Dproperty}
$C$ is said to be
\begin{itemize}
\item[--]\emph{pointed}, if every simple sub-coalgebra of $C$ is one-dimensional;
\item[--]\emph{irreducible}, if $C$ includes a unique simple sub-coalgebra; 
\item[--]\emph{smooth}, if given an embedding $D\subset E$ of super-coalgebras 
such that 
\begin{equation}\label{ECorad}
\operatorname{Corad}E\subset D,
\end{equation}
every super-coalgebra map $D\to C$ can extend to a super-coalgebra map $E\to C$; 
\item[--]\emph{of super Birkhoff-Witt type}, if $C$ is in the form $B(V)\otimes \bigwedge(W)$, where $B(V)$ is the co-free pointed irreducible
cocommutative coalgebra \cite[Section 12.2]{Sw} on a purely even super-vector space $V$, and $\bigwedge(W)$ is the exterior algebra on a purely odd super-vector space $W$ whose elements $w$ are supposed to be primitive, i.e., $\Delta(w)=1\otimes w+w\otimes 1$.  
\end{itemize}
\end{definition}

Here are three remarks. 
First, $C$ is necessarily pointed if $\Bbbk$ is algebraically closed. Second, the meaning of condition \eqref{ECorad}
will be seen from \eqref{EEES} (see also Lemma \ref{Lmean}). 
Finally, we recall the definition of $B(V)$, which is, indeed, a commutative and cocommutative, strictly graded Hopf algebra \cite[p.238]{Sw}. 
Let $C(V)$ denote the co-free coalgebra on $V$ \cite[p.125]{Sw}, which is, indeed, a commutative (and non-cocommutative), strictly graded Hopf algebra.
One has $C(V)=\bigoplus_{n\ge 0}V^{\otimes n}$, as a graded vector space; it is equipped 
with the shuffle product \cite[p.248]{Sw} and the coproduct 
\[
\sum_{r=0}^n\Delta_{r, n-r} : C^n(V) \to \bigoplus_{r=0}^n\, C^r(V) \otimes C^{n-r}(V),\quad n \ge 0,
\]
where $\Delta_{r, n-r} : C^n(V)\to C^r(V) \otimes C^{n-r}(V)$,\ $0\le r \le n$, denote the canonical isomorphisms 
$V^{\otimes n}\xrightarrow{\simeq} V^r\otimes V^{\otimes (n-r)}$. 
For every $n > 0$, the symmetric group $\mathfrak{S}_n$ of degree $n$ naturally acts on $C^n(V)\, (=V^{\otimes n})$. 
By definition, $B(V)$ is the largest cocommutative sub-coalgebra of $C(V)$; it turns out to be a graded Hopf subalgebra of $C(V)$ such that $B^0(V)=\Bbbk$, and for $n >0$, the
$n$-th component $B^n(V)$ consists of $\mathfrak{S}_n$-invariant $n$-tensors\footnote{Choose arbitrarily a basis $v_i$, $i\in I$, of $V$. As an alternative description, $B(V)$ is the tensor product $B(V)=\bigotimes_{i \in I}B(v_i)$ of commutative Hopf algebras, where $B(v_i)=\bigoplus_{n=0}^\infty \Bbbk b^{(i)}_n$ is freely spanned by an $\infty$-divided power sequence $b^{(i)}_0,\ b^{(i)}_1,\ b^{(i)}_2,\dots$ (i.e., $\Delta(b^{(i)}_n)=\sum_{r=0}^nb^{(i)}_r\otimes b^{(i)}_{n-r}$, $n \ge 0$) with $b^{(i)}_0=1$, $b^{(i)}_1=v_i$, 
and is equipped with the product $b^{(i)}_mb^{(i)}_n=\binom{m+n}{m}b^{(i)}_{m+n}$, $m,n\ge 0$. Notice that $b^{(i)}_n$ corresponds to
the $n$-th tensor power $v_i^{\otimes n}\, (\in (V^{\otimes n})^{\mathfrak{S}_n})$ of $v_i$ in the previous description; see \cite[Theorem 12.3.2]{Sw}.}, i.e.,
\begin{equation}\label{Einv}
B^n(V)= (V^{\otimes n})^{\mathfrak{S}_n}.
\end{equation}
This $B(V)$ is co-free in the sense shown by  \cite[Theorem 6.4.3]{Sw}.

For further preliminaries on super-coalgebras, let $C$ be a non-zero super-coalgebra, again.
One sees that the odd part $C_{\bar{1}}$  of $C$ is a co-ideal, 
whence $C_{\bar{0}}\, (=C/C_{\bar{1}})$ is the largest purely even quotient super-coalgebra of $C$. Notice $\operatorname{Corad}C=\operatorname{Corad}(C_{\bar{0}})$.
On the other hand, $C$ includes the largest purely even sub-super-coalgebra denoted by $\underline{C}$, which is explicitly given as the pull-back 
\begin{equation}\label{EunderC}
\underline{C}=\Delta^{-1}(C_{\bar{0}}\otimes C_{\bar{0}})
\end{equation}
of $C_{\bar{0}}\otimes C_{\bar{0}}$ along the coproduct of $C$; see  \cite[Section 3]{M2}.

Given a simple sub-coalgebra $S$ of $C$, we have the largest irreducible sub-coalgebra $C_S$ including $S$, called
the \emph{irreducible component} or \emph{I.C.} of $S$; it is necessarily a sub-super-coalgebra. Moreover, $C$ decomposes into
the direct sum of all I.C.s of simple sub-coalgebras, so that
\begin{equation}\label{EID}
C=\bigoplus_S C_S.
\end{equation}
This is called the \emph{irreducible decomposition} or \emph{I.D.} of $C$.

Suppose that $C$ is pointed. Then the set of all simple sub-coalgebras of $C$ is in a one-to-one correspondence with the set
\[
\operatorname{Gpl}(C):= \{\, x \in C \mid \Delta(x)=x \otimes x,\ \varepsilon(x)=1 \, \}
\]
of all (necessarily, even) group-like elements of $C$, where $x$ corresponds to $\Bbbk x$. 
Through this correspondence, we identify the two sets,
and write $C_x$ for $C_{\Bbbk x}$, so that the I.D. of $C$ turns into
\[
C=\bigoplus_{x\in \operatorname{Gpl}(C)} C_x.
\]

Given $x\in \operatorname{Gpl}(C)$, we let
\[
\operatorname{Prim}_x(C):= \{ \, u \in C \mid \Delta(u)=x\otimes u +u\otimes x\, \}
\]
denote the set of all $x$-\emph{primitive elements} of $C$. This is a sub-super-vector space of $C_x$. 

\subsection{Smooth super-coalgebras}\label{subsec:smooth}
Let $C$ be a non-zero super-coalgebra, as before.

\begin{prop}\label{Psmo}
We have the following. 
\begin{itemize}
\item[(1)] $C$ is smooth if and only if every I.C.\! of $C$ is smooth. 
\item[(2)] If $C$ is smooth and $\operatorname{Gpl}(C)\ne \emptyset$, then given an embedding $D\subset E$ of super-coalgebras, 
every super-coalgebra map $D\to C$ can extend to a super-coalgebra map $E\to C$; cf.\! the definition of smoothness above. 
\item[(3)] $C$ is pointed, irreducible and smooth if and only if it is of super Birkfoff-Witt type.
\end{itemize}
\end{prop}
\begin{proof}
(1)\ Let $D \subset E$ be an embedding of non-zero super-coalgebras. 
Suppose that $D_S$ be the I.C. of a simple
sub-coalgebra $S$ of $D$. Then $S$ is a simple sub-coalgebra of $E$, and its I.C. $E_S$ includes $D_S$. 
Given a super-coalgebra 
map $f : D \to C$, $f(S)$ is a simple sub-coalgebra of $C$, and $f$ restricts to $f|_{D_S} : D_S \to C_{f(S)}$. 
Assume $\operatorname{Corad}E\subset D$. 
Then we have 
\begin{equation}\label{EEES}
E=\bigoplus_SE_S,
\end{equation}
where $S$ ranges over all simple sub-coalgebras of $D$.
Therefore, extending $f$
to $E \to C$ is the same as extending all $f|_{D_S}$ to $E_S \to C_{f(S)}$, where $S$ ranges as above. 
This proves (1).

(2)\ Without the assumption $\operatorname{Corad}E\subset D$, we may have an I.C. $E_T$, where $T\not\subset D$. 
Even in that case, we have super-coalgebra maps $E_T \to C$ given by the counit of $E_T$, if $\operatorname{Gpl}(C)\ne \emptyset$. 
Therefore, the above argument proves (2). 

(3)\ `If'. 
Set $B:=B(V)\otimes \bigwedge(W)$. This is pointed irreducible. It remains to show that $B$ is smooth. 
Let $D \subset E$ be an embedding of super-coalgebras. 
The quotient $D_{\bar{0}}\, (=D/D_{\bar{1}})$ embeds into $E_{\bar{0}}\, (=E/E_{\bar{1}})$. 
Suppose we are given a super-coalgebra map $f : D \to B$. This is the same as saying that we are given a coalgebra map $f' : (D/D_{\bar{1}}=\nobreak)\,
D_{\bar{0}}\to B(V)$ and a super-coalgebra map $f'' : D \to \bigwedge(W)$. 
We wish to prove that these extend to some $E_{\bar{0}}\to B(V)$ and $E \to \bigwedge(W)$. 

Notice $f'(\operatorname{Corad}(D_{\bar{0}}))=\Bbbk \, (=\operatorname{Corad}(B(V)))$, whence the linear map 
\[
g : D_{\bar{0}} \xrightarrow{f'} B(V) \xrightarrow{\mathrm{projection}} B^1(V)=V
\]
vanishes on $\operatorname{Corad}(D_{\bar{0}})$. 
The co-freeness of $B(V)$ \cite[Theorem 12.2.5]{Sw} 
(applied to the induced linear map $f'(D_{\bar{0}})^+\to V$) shows
that $f'$ arises from $g$ so that $f'=\sum_{n\ge 0}f'_n$, where $f'_0=\varepsilon : D_{\bar{0}} \to \Bbbk =B^0(V)$, 
$f'_1 = g : D_{\bar{0}} \to V =B^1(V)$ and the $f'_n$ for $n \ge 2$ is the $(n-1)$-iterated coproduct of $D_{\bar{0}}$ composed with
$(g^{\otimes n})^{\mathfrak{S}_n}$
\[
D_{\bar{0}}\xrightarrow{\Delta_{n-1}}(D_{\bar{0}}^{\otimes n})^{\mathfrak{S}_n}\xrightarrow{(g^{\otimes n})^{\mathfrak{S}_n}}(V^{\otimes n})^{\mathfrak{S}_n}=B^n(V). 
\]
Alternatively, this follows from the result in the special case where $D_{\bar{0}}=B(V)$ and $f'=\mathrm{id}_{B(V)}$.

Here one should notice that for every $d \in D_{\bar{0}}$, the sum $\sum_{n\ge 0}f'_n(d)$ is finite since $g$ vanishes on
$\operatorname{Corad}(D_{\bar{0}})$. Extend $g$ to a linear map $E_{\bar{0}}\to V$ which vanishes on $\operatorname{Corad}(E_{\bar{0}})$.
Then the corresponding coalgebra map $E_{\bar{0}}\to B(V)$ is a desired extension of $f'$. 
Similarly, we obtain a desired extension of $f''$ by using the co-freeness of $\bigwedge(W)$; see  \cite[Section 3]{MT}, again. 

 `Only if'. Suppose that $C$ is pointed, irreducible and smooth.
 Let $x$ be the unique group-like element of $C$. Define $U:=\operatorname{Prim}_x(C)$, and set 
 $B:=B(U_{\bar{0}}) \otimes \wedge(U_{\bar{1}})$. 
 We wish to prove $C \simeq B$. Choose a super-linear map $h:C \to U$ such that $h|_U=\mathrm{id}_U$,
 and  $h$ vanishes on $\Bbbk x\, (=\operatorname{Corad}(C))$. 
 By the co-freeness of $B$, there uniquely exists a super-coalgebra map $\phi : C \to B$ which, composed with the
 projection $B \to B^1(U)=U$, coincides with $h$. By the smoothness of $C$, there exists a super-coalgebra map
 $\psi : B \to C$ which extends the natural embedding 
 \[
 B^0(U)\oplus B^1(U)=\Bbbk \oplus U \to C
 \]
given by $\Bbbk \to \Bbbk x$, $1 \mapsto x$ and the identity $\mathrm{id}_U$. 
The map $\phi$ is injective by \cite[Lemma 11.0.1]{Sw}, since its restriction to $U\, (=\operatorname{Prim}_x(C))$ is so. We claim that $\phi$ is surjective;
this will complete the proof. Consider the graded coalgebra maps associated with $\phi$ and $\psi$ which arise from the coradical filtrations
\cite[Section 9.0]{Sw} on $B$ and $C$. We see that $\operatorname{gr}(\phi\circ \psi)$ coincides with
\[
B=\operatorname{gr} B \xrightarrow{\operatorname{gr}(\psi)}\operatorname{gr} C\xrightarrow{\operatorname{gr}(\phi)}\operatorname{gr} B =B.
\]
Since $\operatorname{gr}(\phi\circ \psi)$ is identical on $U\, (=B^1(U))$, we have $\operatorname{gr}(\phi)\circ \operatorname{gr}(\psi)=\mathrm{id}_B$ by the co-freeness of $B$. Therefore,
$\operatorname{gr}(\phi)$ is surjective, which proves the claim. 
\end{proof}

Let $\mathsf{SComod}^C$ denote the ($\Bbbk$-linear abelian) category of right $C$-super-comodules. 
According to the I.D. \eqref{EID} of $C$, we have an isomorphism
\[
\mathsf{SComod}^C\simeq \bigoplus_S \mathsf{SComod}^{C_S}
\]
of $\Bbbk$-linear abelian categories. To be more explicit, we suppose $M \in \mathsf{SComod}^C$ with structure
$\rho_M : M \to M\otimes C$, and define
\[
M_S := \rho_M^{-1}(M\otimes C_S)
\]
for every simple sub-coalgebra $S$ of $C$. Then we see $M_S\in \mathsf{SComod}^{C_S}$; this is characterized 
as the largest $C_S$-comodule in $M$, and is alternatively presented as the co-tensor product $M_S=M\square_CS$. 
Moreover, $M$ uniquely decomposes into the direct sum
\[
M=\bigoplus_S M_S
\]
of objects of $\mathsf{SComod}^{C_S}$, and similarly, every morphism of $\mathsf{SComod}^{C}$ does. 

We are going to 
dualize (in the super context) the well-known notion of square-zero extensions of algebras and the fact that those extensions 
are classified by the symmetric 2nd Hochschild cohomology; see, e.g.,  \cite[Section 9.3.1]{W}. 

Let $(M, \rho_M)\in \mathsf{SComod}^C$ be as above. By the cocommutativity of $C$, we can (and we do) regard $M$ as a left $C$-super-comodule via 
\[
\lambda_M : M \xrightarrow{\rho_M} M\otimes C \xrightarrow{c_{M,C}} C \otimes M,
\]
and even as a two-sided $C$-super-comodule. 
The co-Hochschild cohomology $H^\bullet(M, C)$ (see \cite[Section 3.1]{Doi}) 
are computed as the cohomology of a standard complex
\begin{equation}\label{Estand}
\cdots \to \mathsf{SMod}_{\Bbbk}(M,C^{\otimes {n-1}})\to \mathsf{SMod}_{\Bbbk}(M,C^{\otimes n})\to  \mathsf{SMod}_{\Bbbk}(M,C^{\otimes (n+1)})\to \cdots. 
\end{equation}
The 2-differential $\partial^2$, for example, is given by
\[
\begin{split}
\partial^2 \sigma(m):=\ &(\mathrm{id}_C\otimes \sigma)(\lambda_M(m))-(\Delta \otimes \mathrm{id}_C)(\sigma(m))\\ &+(\mathrm{id}_C\otimes\Delta)(\sigma(m))-(\sigma\otimes\mathrm{id}_C)(\rho_M(m)),
\end{split}
\]
where $\sigma  \in \mathsf{SMod}_{\Bbbk}(M,C^{\otimes 2})$,\ $m \in M$.
What we need is the symmetric part  
\[
H^2_s(M, C)=Z^2_s(M, C)/B^2(M, C)
\]
of the 2nd co-Hochschild cohomology $H^2(M, C)$; this is defined to be the vector space $Z^2_s(M, C)$
of those 2-cocycles $\sigma$ which are \emph{symmetric},
i.e., $c_{C,C}\circ \sigma =\sigma$, divided by the sub-space $B^2(M, C)$ of the (necessarily, symmetric) 2-coboundaries. We see
\[
H^2_s(M, C)=\prod_S H^2_s(M_S, C_S),
\]
as well as $H^\bullet(M, C)=\prod_S H^\bullet(M_S, C_S)$, where $S$ ranges over all simple sub-coalgebras of $C$. 

Let $C \subset F$ be an embedding of super-coalgebras. 
Define $\wedge^1_FC:= C$. For $n \ge 2$, define 
\[
\wedge^n_FC := \operatorname{Ker}(F \xrightarrow{\Delta_{n-1}}F^{\otimes n}\to (F/C)^{\otimes n}),
\]
the kernel of the composition of the $(n-1)$-iterated coproduct of $F$ with the natural projection onto $(F/C)^{\otimes n}$. 
This is defined in \cite[Section 9.0]{Sw}, called the \emph{wedge}; this should be distinguished from the exterior product.
For simplicity, we will write $\wedge^nC$ for $\wedge^n_FC$. 
We have a tower of sub-super-coalgebras of $F$ including $C$,
\[
C=\wedge^1C\subset \wedge^2C\subset \cdots \subset \wedge^nC\subset \cdots. 
\]
\begin{lemma}\label{Lmean}
$\bigcup_{n\ge 1}\wedge^nC=F$ if and only if $\operatorname{Corad} F \subset C$. 
\end{lemma}
\begin{proof}
This holds since $\operatorname{Corad} F$ is the smallest sub-coalgebra $K$ of $F$ such that $\bigcup_{n\ge 1}\wedge^nK=F$, as is seen
 from \cite[Corollary 9.0.4, Proposition 11.1.1]{Sw}. 
\end{proof}

 \begin{definition}
 We say that $C \subset F$ is \emph{$\wedge^2$-saturated}, if $\wedge^2C=F$, or in other words, if $\Delta(F) \subset C \otimes F + F\otimes C$. 
\end{definition}

If this is the case, $F/C$ is naturally a $C$-super-comodule.

Fix a non-zero super-coalgebra $C$ and $M \in \mathsf{SComod}^{C}$. 
A \emph{$\wedge^2$-saturated extension of $C$ by $M$} is a sequence $0 \to C \to F \to M \to 0$, where $F$ is a super-coalgebra,
$C \to F$ is a $\wedge^2$-saturated embedding of super-coalgebras, and $F \to M$ induces an isomorphism $F/C \simeq M$ 
in $\mathsf{SComod}^{C}$; this is the dual notion of square-zero extensions of algebras. 
Such an extension is said to be \emph{equivalent} to another $0 \to C \to F' \to M \to 0$, if there is a super-coalgebra map (necessarily,
isomorphism) $F \to F'$ which restricts to $\operatorname{id}_C$ and induces $\operatorname{id}_M$. 
Also, such an extension is said to be \emph{split}, if the super-coalgebra map $C \to F$ splits. 
If this is the case, any equivalent extension is split, as well. 

Let $\mathrm{Ext}(M, C)$ denote the set of all equivalence classes of
$\wedge^2$-saturated extensions of $C$ by $M$. 

\begin{lemma}\label{LExt}
Let $C$ and $M$ be as above.
\begin{itemize}
\item[(1)]
Given a symmetric 2-cocycle $\sigma : M\to C \otimes C$, we have
a $\wedge^2$-saturated extension of $C$ by $M$, 
\begin{equation}\label{Esat}
(C \oplus_{\sigma}M)=\ 0 \to C \to C\oplus_{\sigma} M \to M \to 0,
\end{equation}
where $C\oplus_{\sigma} M$ is the super-vector space $C \oplus M$ equipped with the coproduct and the counit which extend those $\Delta_C$, $\varepsilon_C$ of $C$ so that
\begin{equation}\label{Edelep}
\Delta|_M = \sigma : M \to C \otimes C,\quad \varepsilon|_M = (\varepsilon_C \otimes \varepsilon_C)\circ \sigma : M \to \Bbbk,
\end{equation}
and the maps $C \to C\oplus_{\sigma} M$, $C\oplus_{\sigma} M \to M$ are the obvious ones.
\item[(2)]
$\sigma \mapsto (C \oplus_{\sigma}M)$ induces a bijection $H^2_s(M,C) \xrightarrow{\simeq} \mathrm{Ext}(M,C)$. 
\end{itemize}
\end{lemma}

This is a dual result of the well-known, cohomological description 
of square-zero algebra extensions; its proof can be dualized to prove the lemma.

Notice that the zero cohomology-class corresponds to the equivalence class of the split extensions. 

\begin{prop}\label{Pcoh}
For a non-zero super-coalgebra $C$, the following are equivalent:
\begin{itemize}
\item[(a)] $C$ is smooth;
\item[(b)] Given an embedding $D\subset E$ of finite-dimensional irreducible super-coalgebras, 
every super-coalgebra map $D\to C$ can extend to a super-coalgebra map $E\to C$; 
\item[(c)] $H^2_s(M, C)=0$ for every $M\in \mathsf{SComod}^C$;
\item[(d)] $H^2_s(M, C)=0$ for every finite-dimensional $M\in \mathsf{SComod}^C$;
\item[(e)] $H^2_s(S, C)=0$ and $H^2_s(\Pi S, C)=0$ for every simple sub-coalgebra $S$ of $C$,
where $\Pi S$ denotes the parity shift of the $C$-super-comodule $S$. 
\end{itemize}
\end{prop}
\begin{proof}
(a) $\Rightarrow$ (b) and (c) $\Rightarrow$ (d) $\Rightarrow$ (e)  are obvious. 
We prove (e) $\Rightarrow$ (b) $\Rightarrow$ (a) $\Rightarrow$ (c).  

(b) $\Rightarrow$ (a).\ 
Assume (b). Let $D\subset E$ be an embedding of super-coalgebras 
such that $\operatorname{Corad}E\subset D$. It decomposes into the direct sum of embeddings $D_S \subset E_S$, where $S$ ranges over all simple sub-coalgebras of $D$ (or equally, of $E$).   
To prove that a super-coalgebra map $f : D \to C$ can extend to $E \to C$, we may assume $D$ and $E$ are irreducible
by replacing them with $D_S$ and $E_S$. 
Consider all pairs $(E', f')$ of a sub-super-coalgebra $E'$ of $E$ which include $D$
and a super-coalgebra map $f' : E' \to C$ which extends the $f$ above. By Zorn's Lemma we have a special pair $(E',f')$ which is maximal
with respect to the natural order. 
We claim $E'=E$; this will verify (a). Indeed, if $E'\subseteq E$,
we have a finite-dimensional sub-super-coalgebra $F$ of $E$ such that $E'\cap F \subsetneq F$. By condition (b) for the last embedding,
$f'|_{E'\cap F}$ can extend to some $g : F \to C$. One sees that $f'$ and $g$ uniquely extends to $E'+F \to C$. This contradicts the
maximality of $(E',f')$, proving the claim. 

(e) $\Rightarrow$ (b).\ 
Let $S$ be a simple super-coalgebra. Let $D \subset E$ be an embedding of finite-dimensional irreducible super-coalgebras
such that $S=\operatorname{Corad} D\, (=\operatorname{Corad} E)$. 
Notice $E=\bigcup_{n>0}\wedge^n D$ by Lemma \ref{Lmean}. We have a tower of sub-super-coalgebras,
\[
D \subset \wedge^2 D  \subset \wedge^4 D \subset \cdots \subset \wedge^{2^r} D \subset \cdots,
\]
in which each embedding $\wedge^{2^r} D\subset \wedge^{2^{r+1}} D$, $r\ge 0$, is $\wedge^2$-saturated, as follows from
$(\wedge^m D)\wedge (\wedge^n D)=\wedge^{m+n}D$.

Assume (e). 
To prove that a given super-coalgebra map $f : D \to C$ can extend to $E \to C$, we may suppose $D \subset E$ is $\wedge^2$-saturated, by replacing
it with $\wedge^{2^r} D\subset \wedge^{2^{r+1}} D$, $r\ge 0$. Define $M:=E/D$. Then we have a $\wedge^2$-saturated extension
$0\to D \to E \to M\to 0$.
Lemma \ref{LExt} (for $C$) applied to $D$ shows that $E=D \oplus_{\sigma} M$ for some symmetric 2-cocycle $\tau : M \to D \otimes D$. 
Given a $D$-sub-super-comodule $N$. The restriction $\tau:=\sigma|_N$ of $\sigma$ to $N$ constructs a super-coalgebra 
$F=D \oplus_{\tau} N$ such that $D \subset F \subset E$. Since these two embeddings are $\wedge^2$-saturated, we may suppose by the induction
on the length of $M$ that $M$ is simple, or explicitly, $M=S$ or $\Pi S$. 

Let 
\[
\begin{xy}
(0,8)   *++{D}  ="1",
(17,8)  *++{E} ="2",
(0,-7) *++{C} ="3",
(17,-7) *++{P} ="4",
{"1" \SelectTips{cm}{} \ar @{^(->}"2"},
{"1" \SelectTips{cm}{} \ar @{->}_{f} "3"},
{"3" \SelectTips{cm}{} \ar @{^(->} "4"},
{"2" \SelectTips{cm}{} \ar @{->} "4"}
\end{xy}
\]
be the push-out of $f : D \to C$ and the embedding $D \hookrightarrow E$. Explicitly, $P$ is the quotient super-coalgebra of 
$C \oplus E$ by the super-coideal consisting of the elements $f(d)-d$, $d \in D$. We have a $\wedge^2$-saturated extension
\[
0 \to C \to P \to M \to 0
\]
of $C$ by $M$. This is split by (e), as is seen from Lemma \ref{LExt}. 
A splitting $P \to C$, composed with the map $E \to P$ in the above push-out, gives a desired extension
of $f$. 

(c) $\Rightarrow$ (a). This follows by modifying the above proof of (e) $\Rightarrow$ (b) into a simpler situation. 
\end{proof}

\begin{corollary}\label{Cbase}
For a non-zero super-coalgebra $C$, the following are equivalent:
\begin{itemize}
\item[(a)] $C$ is smooth;
\item[(b)] The $\bar{\Bbbk}$-super-coalgebra $C \otimes \bar{\Bbbk}$ is smooth, where
$\bar{\Bbbk}$ denotes the algebraic closure of $\Bbbk$;
\item[(c)] For any field extension $\ell/\Bbbk$, the $\ell$-super-coalgebra $C \otimes \ell$ 
is smooth;
\item[(d)] For some field extension $\ell/\Bbbk$, the $\ell$-super-coalgebra $C \otimes \ell$ 
is smooth.
\end{itemize}
\end{corollary}
\begin{proof}
(c) $\Rightarrow$ (d) is trivial. First, we prove (d) $\Rightarrow$ (a); this shows (b) $\Rightarrow$ (a). It then remains to prove
(a) $\Rightarrow$ (b) $\Rightarrow$ (c). 

(d) $\Rightarrow$ (a).\ 
Let $\ell/\Bbbk$ be a field extension. Let $M$ be a finite-dimensional $C$-super-comodule.
The standard complex 
\[
\cdots \to \mathsf{SMod}_{\ell}(M\otimes \ell,C^{\otimes n}\otimes \ell)\to \mathsf{SMod}_{\ell}(M\otimes \ell,C^{\otimes(n+1)}\otimes \ell)\to \cdots
\]
for computing $H^{\bullet}(M\otimes \ell, C\otimes \ell)$ is naturally identified with the base extension
\[
\cdots \to \mathsf{SMod}_{\Bbbk}(M,C^{\otimes n})\otimes \ell 
\to \mathsf{SMod}_{\Bbbk}(M,C^{\otimes (n+1)})\otimes \ell\to \cdots
\]
of the standard complex for computing $H^{\bullet}(M, C)$. Moreover, we see
\[
H^2_s(M\otimes\ell, C\otimes \ell)=H^2_s(M, C)\otimes\ell.
\]
Assume that $C \otimes \ell$ is smooth. The above equation shows $H^2_s(M, C)=0$ for every finite-dimensional $M$, which implies (a) by Proposition \ref{Pcoh}. 

(a) $\Rightarrow$ (b).\ Assume (a). To show (b), we may suppose by Proposition \ref{Psmo} (1) that $C$ is irreducible. Let $S$ be the unique simple sub-coalgebra of $C$. 
We have a finite field extension $\ell/\Bbbk$ such that $S \otimes \ell$ and hence $C\otimes \ell$ are pointed. 
Let $N$ be a $C \otimes \ell$-super-comodule. Its structure $N \to N\otimes_{\ell} (C \otimes \ell)$ is naturally identified with a map
$N \to N \otimes C$, via which we can regard $N$ as a $C$-super-comodule, as well. 
Since $\ell$ is finite-dimensional over $\Bbbk$, the standard complex 
\[
\cdots \to \mathsf{SMod}_{\ell}(N,C^{\otimes n}\otimes \ell)\to \mathsf{SMod}_{\ell}(N,C^{\otimes(n+1)}\otimes \ell)\to \cdots
\]
for computing $H^{\bullet}(N, C\otimes \ell)$ is naturally identified with the base extension
\[
\cdots \to \mathsf{SMod}_{\Bbbk}(N,C^{\otimes n})\otimes \ell 
\to \mathsf{SMod}_{\Bbbk}(N,C^{\otimes (n+1)})\otimes \ell\to \cdots
\]
of the standard complex for computing $H^{\bullet}(N, C)$, where $N$ is regarded as a $C$-super-comodule. 
Moreover, we see 
\[
H^2_s(N, C\otimes \ell)= H^2_s(N,C)\otimes \ell. 
\]
This vanishes by (a). 
It follows that $C \otimes \ell$ is smooth, or equivalently (by Proposition \ref{Psmo} (3)), every I.C. of $C \otimes \ell$ is of super Birkhoff-Witt type. 
Therefore, every I.C. of $C \otimes \bar{\Bbbk}$ is, as well. This verifies (b). 

(b) $\Rightarrow$ (c).\ We have proven (a) $\Leftrightarrow$ (b); this tells that $C$ is smooth if and only if $C\otimes \bar{\Bbbk}$ is 
of super Birkhoff-Witt type. Assume (b), i.e., the last condition is satisfied. Since $\bar{\Bbbk}\subset \bar{\ell}$, 
$C\otimes \bar{\ell}\, (=(C\otimes \ell)\otimes_{\ell}\bar{\ell})$ is 
of super Birkhoff-Witt type. The above equivalence (for $C$) applied to $C\otimes \ell$ verifies (b). 
\end{proof}

\section{Hopf superalgebras and their free action}\label{sec:Hopf}

\subsection{Equivariant smoothness}\label{subsec:eqsmooth}
Let $J$ be a Hopf superalgebra.
Then $\operatorname{Gpl}(J)$ forms a group. We let $e$ denote the identity element of the group, which coincides with the identity element of $J$. 
Let
\[
\mathfrak{g}:=\mathrm{Prim}_e(J)
\]
denote the set of all $e$-primitive elements of $J$; this form a Lie superalgebra with respect to the super-bracket; one needs a care, 
as found, e.g., in \cite[Section 2.1]{HMT}
for the definition of Lie superalgebras in characteristic $3$. 
The I.C. $J_e$ of $e$ is a Hopf sub-superalgebra of $J$, which
coincides with the universal envelope $U(\mathfrak{g})$ of $\mathfrak{g}$, if $\operatorname{char}\Bbbk =0$. 
The largest purely even sub-super-coalgebra $\underline{J_e}$ of $J_e$ \textup{(}see \eqref{EunderC}\textup{)} is an ordinary Hopf algebra
(see \cite[Proposition 3.2]{M2}, and also Lemma \ref{Lunder} below), which coincides with 
the universal envelope $U(\mathfrak{g}_{\bar{0}})$ of $\mathfrak{g}_{\bar{0}}$, if $\operatorname{char}\Bbbk =0$; one sees that
$\mathfrak{g}_{\bar{0}}$ is, indeed, a Lie algebra. Also, $\underline{J_e}$ coincides with the I.C. $\underline{J}_e$ of $e$
in $\underline{J}$. Moreover, we have an identity-preserving, left $\underline{J}_e$-linear isomorphism
\[
J_e \simeq \underline{J}_e\otimes \bigwedge(\mathfrak{g}_{\bar{1}})
\]
of super-coalgebras; see \cite[Theorem 3.6]{M2}. 
The Milner-Moore Theorem states that if $J$ is pointed, we have
\[
J = J_e \rtimes \mathrm{Gpl}(J),
\]
the semi-direct product with respect to the $\mathrm{Gpl}(J)$-action as  inner automorphisms. 

Let
\[
\mathsf{SMod}_{J}=(\mathsf{SMod}_{J},\otimes,\Bbbk)
\]
denote the symmetric monoidal category of $J$-modules in $\mathsf{SMod}_{\Bbbk}$. Indeed, this is monoidal with respect to the tensor product $M \otimes M'$ of objects and the unit object $\Bbbk$, 
where $J$ acts on $M \otimes M'$ through the coproduct of $J$, and on 
$\Bbbk$ through the counit; it is symmetric with respect to the supersymmetry. 

\begin{convention}
In what follows, all coalgebras in $\mathsf{SMod}_{J}$ are assumed to be cocommutative.
\end{convention}

Notice that $J$ is naturally such a coalgebra in the category.

\begin{definition}
A coalgebra $C$ in $\mathsf{SMod}_{J}$
is said to be \emph{equivariantly smooth} or $J$-\emph{smooth}, if 
given an embedding $D\subset E$ of coalgebras in $\mathsf{SMod}_{J}$
such that $\operatorname{Corad}E\subset D$, every $J$-linear super-coalgebra map $D\to J$ can extend to such a map $E\to J$. 
\end{definition}
 
This is a natural, categorical generalization of the notion of smoothness. Our main interest is in equivariant smoothness
of $J$. 

\begin{prop}\label{PJsmooth}
For a Hopf superalgebra $J$, the following are equivalent:
\begin{itemize}
\item[(a)] $J$ is smooth as a super-coalgebra;
\item[(b)] $J$ is $J$-smooth;
\item[(c)] $\underline{J}_e$ is of Birkhoff-Witt type, i.e., $\underline{J}_e\simeq B(V)$, where $V$ is a vector space;
\item[(d)] $H^2_s(\Bbbk, J)$ and $H^2_s(\Pi \Bbbk, J)$ vanish, where $\Bbbk$ and $\Pi \Bbbk$ are regarded as trivial $J$-super-comodules. 
\end{itemize}
These are always satisfied if $\operatorname{char}\Bbbk=0$.
\end{prop}
\begin{proof}
We prove (b) $\Leftrightarrow$ (d),\ (a) $\Leftrightarrow$ (b) and (a) $\Leftrightarrow$ (c), in this order. 

(b) $\Leftrightarrow$ (d).\ 
Let $C$ be a coalgebra in $\mathsf{SMod}_{J}$, and let $M$ be a $C$-comodule in the category. 
Arguing in $\mathsf{SMod}_{J}$ (just as we did in $\mathsf{SMod}_{\Bbbk}$), we construct a complex, 
\begin{equation}\label{EcpxC}
\cdots \to \mathsf{SMod}_{J}(M,\ C^{\otimes  n})
\to \mathsf{SMod}_{J}(M,\ C^{\otimes(n+1)})\to \cdots,
\end{equation}
analogous to  \eqref{Estand} (which is, in fact, a sub-complex of  \eqref{Estand}), 
and see that \tc{the associated symmetric 2nd cohomology, which we denote by 
\[
H^2_s(M, C)_{ \mathsf{SMod}_{J}},
\]
classifies those $\wedge^2$-saturated extensions of $C$ by $M$ in $\mathsf{SMod}_{J}$ which are
split as short exact sequences in the category. 
Such an extension is in the form
\begin{equation}\label{Esat1}
(C \oplus_{\sigma}M)=\ 0 \to C \to C\oplus_{\sigma} M \to M \to 0,
\end{equation}
which looks the same as \eqref{Esat}. One should notice that the middle term here is the direct sum $C\oplus M$ in $\mathsf{SMod}_{J}$, and it has
the coalgebra structure given by a symmetric $2$-cocycle in $\mathsf{SMod}_{J}(M,\ C^{\otimes  2})$, just as in \eqref{Edelep}.}

Now, suppose $C=J$. Thus, $M$ is a $J$-comodule in 
$\mathsf{SMod}_{J}$. Let $\rho : M\to M\otimes J$ be the structure map. Define a super-vector space by
\[
W:=\{\, w \in M\mid \rho(w)=w\otimes 1\, \}.
\]
The Hopf-Module Theorem \cite[Theorem 4.1.1]{Sw} shows that
\begin{equation}\label{EWJM}
W\otimes J\to M,\quad w\otimes a \mapsto wa
\end{equation}
is an isomorphism \tc{of} $J$-comodules in $\mathsf{SMod}_{J}$, where $J$ acts and co-acts on the source through the tensor factor $J$.
The complex \eqref{EcpxC} turns into 
\begin{equation}\label{EcpxJ}
\cdots \to \mathsf{SMod}_{J}(W\otimes J,\ J^{\otimes  n})
\to \mathsf{SMod}_{J}(W\otimes J,\ J^{\otimes(n+1)})\to \cdots,
\end{equation}
which is naturally identified with the standard complex
\[
\cdots \to \mathsf{SMod}_{\Bbbk}(W,J^{\otimes n})\to \mathsf{SMod}_{\Bbbk}(W,J^{\otimes (n+1)})\to \cdots
\]
for computing $H^\bullet(W, J)$, where $W$ is regarded as a trivial $J$-super-comodule. 
\tc{We can now conclude}
\begin{equation}\label{EH2}
\begin{split}
\tc{H^2_s(J, M)_{\mathsf{SMod}_{J}}}&\tc{=H^2_s(W, J)}\\
&\tc{=H^2_s(\Bbbk, J)^{\dim W_{\bar{0}}}\oplus H^2_s(\Pi\Bbbk, J)^{\dim W_{\bar{1}}}.}
\end{split}
\end{equation}

\tc{One also sees from the isomorphism \eqref{EWJM} that $M$ is a projective object in $\mathsf{SMod}_{J}$.
It follows that every $\wedge^2$-saturated extensions of $J$ in $\mathsf{SMod}_{J}$
(see \eqref{Esat1}) is necessarily split as a short exact sequence in $\mathsf{SMod}_{J}$.
The same argument as in the proof of Proposition \ref{Pcoh} shows that $J$ is $J$-smooth if and only if $H^2_s(J, M)_{\mathsf{SMod}_{J}}=0$
for every $M \in \mathsf{SMod}_{J}$.
This, combined with \eqref{EH2}, proves (b) $\Leftrightarrow$ (d).}


(a) $\Rightarrow$ (b).\ This follows from the just-proven equivalence. 

(b) $\Rightarrow$ (a).\ 
Assume (b). 
Suppose we are given an embedding $D\subset E$ of super-coalgebras
such that $\operatorname{Corad}E\subset D$.
Let $f : D \to J$ be a super-coalgebra map. 
We have the embedding $D\otimes J \subset E\otimes J$ 
of coalgebras in $\mathsf{SMod}_J$. 
By \cite[Proposition 11.1.1]{Sw}, we have
\[
\operatorname{Corad}(E\otimes J)\subset (\operatorname{Corad}E)\otimes (\operatorname{Corad}J)
\subset D\otimes J. 
\]
The map $f' : D\otimes J \to J$, $f'(z \otimes a)=f(z)a$ is seen to be a coalgebra morphism 
in $\mathsf{SMod}_J$. By (b) this extends to some coalgebra morphism 
$f'' : E \otimes J\to J$ in $\mathsf{SMod}_J$. The restriction $f''|_{E\otimes \Bbbk}$
of $f''$ onto $E\otimes \Bbbk =E$
is a desired extension of $f$. 

(a) $\Leftrightarrow$ (c).\ 
Let $\bar{\Bbbk}$ denote the algebraic closure of $\Bbbk$, as before. 
Notice $\underline{J}_e\otimes \bar{\Bbbk}=\underline{J\otimes \bar{\Bbbk}}_{e\otimes 1}$. 
By Proposition \ref{Psmo} (3) and Corollary \ref{Cbase}, (a) $\Leftrightarrow$ (b), we may suppose that $J$ is pointed by replacing it with $J \otimes \bar{\Bbbk}$. 
The desired result follows since we then have $J\simeq \underline{J}_e \otimes \bigwedge(\mathfrak{g}_{\bar{1}})\otimes \Bbbk\mathrm{Glp}(J)$, in which $\bigwedge(\mathfrak{g}_{\bar{1}})$ and $\Bbbk\mathrm{Glp}(J)$ are smooth. 

The last assertion in $\operatorname{char}\Bbbk=0$ follows, since  $\underline{J}_e$ is then isomorphic to $U(\mathfrak{g}_{\bar{0}})$ which is of Birkhoff-Witt type. 
\end{proof}

\begin{rem}
In view of Proposition \ref{PJsmooth} and Corollary \ref{Cbase}, we see from \cite[Theorem 3.6 (b)]{T3} the following.
\begin{fact}[\textup{see \cite[Theorem 1.2 (2)]{EMS} for a dual result}]
A cocommutative Hopf 
algebra $J$ over a field of positive characteristic $p$ is smooth as a cocommutative coalgebra if and only if the Vershiebung map
$\mathcal{V}_J : J \to J\otimes \Bbbk^{1/p}$ is surjective.
\end{fact}
A remark is that the fact is not generalized to the super context. Indeed, when $p>2$, the Hopf superalgebra
$\bigwedge(W)$, where $W$ is a purely odd super-vector space, is smooth, but the map $\mathcal{V}_{\bigwedge(W)}$ is trivial, i.e., it factors through
the counit of $\bigwedge(W)$. Here, one should notice that the Frobenius (i.e., $p$-th power) map $F_R : R\otimes \Bbbk^{1/p} \to R$ is defined
for every superalgebra $R$, and as its dual, the Vershiebung map is defined for every super-coalgebra. 
\end{rem}
\subsection{The main results in the Hopf algebra language}\label{subsec:cosmash}
Let $J$ be a Hopf superalgebra, and 
let $J^+=\operatorname{Ker}(\varepsilon)$ denote its augmentation ideal. 
Let $C$ be a non-zero coalgebra in $\mathsf{SMod}_{J}$. 

The following is easy to see.

\begin{lemma}\label{LC/J}
$C/CJ^+$ is a quotient super-coalgebra of $C$, and we have a co-equalizer diagram
\[
C\otimes J \rightrightarrows C \to C/CJ^+
\]
in the category of super-coalgebras, where the paired arrows indicate the action and $\mathrm{id}_C\otimes \varepsilon$. 
\end{lemma}

This is translated into Lemma \ref{LX/G} in Section \ref{subsec:Main}. 
 
\begin{lemma}[\text{see \cite[Theorem 3.1]{M1})}]\label{Lcosmash}
For $J$ and $C$ as above, the following are equivalent:
\begin{itemize}
\item[(a)] 
There exists a morphism $C \to J$ 
of coalgebras in $\mathsf{SMod}_J$;
\item[(b)]
There exists an isomorphism of coalgebras in $\mathsf{SMod}_{J}$
\begin{equation}\label{ECC}
C~\xrightarrow{\simeq}~C/CJ^+\otimes J
\end{equation}
which is compatible with the natural maps to $C/CJ^+$. 
\end{itemize}
\end{lemma}

\begin{definition}\label{Dcosmash}
If the above equivalent conditions are satisfied, we say that $C$ is $J$-\emph{co-smash}. The term stems from the dual notion 
of module algebras over a Hopf algebra being \emph{smash} \cite{Doi2}, \cite[Section 7.2]{Sw}. 
\end{definition}

\begin{proof}[\text{Proof of Lemma \ref{Lcosmash}}]
(a)$\Rightarrow$(b).\ Let $\gamma : C \to J$ be a morphism as in (a). The Hopf-Module Theorem \cite[Theorem 4.1.1]{Sw} (see also \cite[Theorem 1]{T2}) shows that the map $C \to C/CJ^+ \otimes J$ given by 
\begin{equation}\label{Ecmapsto}
c \ \mapsto\  (c_{(1)}~\mathrm{mod}(CJ^+)) \otimes \gamma(c_{(2)})
\end{equation}
is an isomorphism as in (b).

(b)$\Rightarrow$(a).\ An isomorphism
$C\xrightarrow{\simeq}C/CJ^+\otimes J$ as in (b), composed with $\varepsilon_{C/CJ^+}\otimes \operatorname{id}_J:C/CJ^+\otimes J\to \Bbbk\otimes J=J$, gives a morphism as in (a). 

In fact, the morphisms as in (a) and the isomorphisms as in (b) are in one-to-one correspondence, as is easily seen. 
\end{proof}

\begin{theorem}\label{Tcosmash}
Let $J$ be a Hopf superalgebra. Let $C$ be a non-zero
coalgebra in $\mathsf{SMod}_J$ such that the $J$-action is free in the sense that the map 
\begin{equation}\label{ECJ}
\alpha : C\otimes J \to C \otimes C,\quad \alpha(c\otimes a)=c_{(1)}\otimes c_{(2)}a 
\end{equation} 
is injective. 
Assume
\begin{itemize}
\item[(i)]
$J$ is smooth as a super-coalgebra, and
\item[(ii)]
$C$ and $J$ are pointed.
\end{itemize}
Then $C$ is $J$-co-smash. 
In this case, $C/CJ^+$ is smooth if and only if $C$ is. 
\end{theorem}

We see that this is translated into Theorem \ref{TMain},
in view of Lemma \ref{Lcosmash} and the following lemma (for $f$ applied to the above $\alpha$). 

\begin{lemma}[\textup{\cite[Lemma 4.4 (ii)]{ST}}]\label{Lmono}
Let $D$ and $E$ be super-coalgebras. For a super-coalgebra map $f : D \to E$, the following are equivalent:
\begin{itemize}
\item[(a)] $f$ is injective;
\item[(b)] $f$ is a monomorphism of super-coalgebras;
\item[(c)] For every superalgebra $R$, the map 
\[
\operatorname{Sp}^*(f)_R : \operatorname{Sp}^*(D)(R)\to \operatorname{Sp}^*(E)(R)
\]
is injective.
\end{itemize}
\end{lemma}
\begin{proof}
(a) $\Rightarrow$ (b) is obvious.

(b)  $\Rightarrow$ (c).\ Let $F$ be a super-coalgebra. If $F$ is finite-dimensional, $\operatorname{Sp}^*(D)(F^*)$ is naturally identified
with the set $\mathsf{SCoalg}(F, D)$ of all super-coalgebra maps $F \to D$. 
In general, $F$ is presented so that $F=\bigcup_{\lambda}F_{\lambda}$,
as a directed union of finite-dimensional sub-super-coalgebras $F_{\lambda}$. The map $\mathsf{SCoalg}(F, D)\to \mathsf{SCoalg}(F, D)$
induced by $f$ is identified with the projective limit of $\operatorname{Sp}^*(f)_{F_{\lambda}^*}$. 
From this we see (b)  $\Rightarrow$ (c).

(c)  $\Rightarrow$ (a).\ To prove this we may suppose by the base extension to $\bar{\Bbbk}$ that $D$ and $E$ are pointed, since for 
every superalgebra $R$ over $\bar{\Bbbk}$, the map $\operatorname{Sp}^*_{\bar{\Bbbk}}(f\otimes \mathrm{id}_{\bar{\Bbbk}})_R$ is identified with the map $\operatorname{Sp}^*(f)_R$ for which $R$ is regarded as a superalgebra over $\Bbbk$. 

Assume (c). Since $\operatorname{Sp}^*(f)_\Bbbk$ is injective, $f$ restricts to an injection $\operatorname{Gpl}(D) \to \operatorname{Gpl}(E)$,
whence $f$ is the direct sum
\[
\bigoplus_{x\in \mathrm{Gpl}(D)}f|_{D_x} : (D=)\! \bigoplus_{x\in \mathrm{Gpl}(D)}D_x\to \bigoplus_{x\in \mathrm{Gpl}(D)}E_{f(x)}\, (\subset E)
\]
of $f|_{D_x}:D_x \to E_{f(x)}$, $x\in \mathrm{Gpl}(D)$. 
Choose $x \in \operatorname{Gpl}(D)$. Since $\operatorname{Sp}^*(f)_{\Bbbk[t]/(t^2)}$ is injective, $f$ restricts to an injection
$\operatorname{Prim}_x(D_x) \to \operatorname{Prim}_{f(x)}(E_{f(x)})$, whence $f|_{D_x}$ is injective by \cite[Lemma 11.0.1]{Sw}.
This shows (a). 
\end{proof}

\begin{proof}[Proof of Theorem \ref{Tcosmash}]
Let us be in the situation of the theorem. 

By restriction of the $J$-action on $C$,\ the group $\operatorname{Gpl}(G)$ acts freely on the set $\operatorname{Gpl}(C)$. 
By (ii) we have the I.D.s
\[
C=\bigoplus_{x \in \operatorname{Gpl}(C)}C_x,\quad J=\bigoplus_{g \in \operatorname{Gpl}(J)}J_g.
\]

Choose $x \in \operatorname{Gpl}(C)$ and $g \in \operatorname{Gpl}(J)$. 
The super-coalgebras
$C\otimes J$ and $C\otimes C$ are pointed, and the former, for example, has $C_x\otimes J_g$ as the I.C. 
of the grouplike $x\otimes g$. It maps, through the map $\alpha$ in \eqref{ECJ}, into the I.C.
$C_x\otimes C_{xg}$ of $x\otimes xg$. Therefore,
$\alpha$
restricts to an injective super-coalgebra map $C_x \otimes J_g \to C_x \otimes C_{xg}$. 

Let $g$ range over $\operatorname{Gpl}(J)$, and set
$o(x):=\{ \, xg\mid g \in
\operatorname{Gpl}(J)\, \}$, the orbit of $x$. 
Then the last super-coalgebra maps amount to an injective coalgebra morphism
\[
C_x \otimes J \to C_x \otimes C_{o(x)}
\]
in $\mathsf{SMod}_J$, where
$C_{o(x)}:=\bigoplus_{y\in o(x)}C_{y}$, and $J$ is supposed to act on the tensor
factor $C_{o(x)}$ of the target. This injection, regarded as an embedding,
the coradical $\Bbbk x\otimes \Bbbk o(x)$ of the target  
coincides with the coradical 
$\Bbbk x\otimes \Bbbk \operatorname{Gpl}(J)$ 
of the source. 
By (i) and Proposition \ref{PJsmooth}, 
the coalgebra morphism $\varepsilon \otimes \mathrm{id}_J : C_x \otimes J\to J$ in $\mathsf{SMod}_J$,
extends to such a morphism $C_x \otimes C_{o(x)} \to J$. 
The thus obtained morphism, composed with the embedding
$x \otimes C_{o(x)}\hookrightarrow C_x \otimes C_{o(x)}$, gives a coalgebra morphism $(x \otimes C_{o(x)}=)\, C_{o(x)}\to J$
in $\mathsf{SMod}_J$.
When $o(x)$ ranges over all orbits, the last morphisms amount to a coalgebra morphism $C \to J$ in $\mathsf{SMod}_J$, whence $C$ is $J$-co-smash.

By Lemma \ref{Lcosmash}, we have an isomorphism as in \eqref{ECC}. By (i), $C/CJ^+$ is smooth if and only if $C$ is. 
\end{proof}

Here are some remarks.

\begin{rem}\label{Rcoext1}
A familiar example shows that the conclusion of 
Theorem \ref{Tcosmash} can fail to hold under assumption (i) alone, as is seen below. 
Suppose that $\ell/\Bbbk$ is a 
finite Galois extension of fields with Galois group $\Gamma=\operatorname{Gal}(\ell/\Bbbk)$. 
Then $\ell$ is a $H$-Galois extension (see \cite[Section 8.1]{Mo}, \cite[Section 6.4]{DNR}) over $\Bbbk$, where  $H:=(\Bbbk \Gamma)^*$, the dual Hopf 
algebra of the group algebra $\Bbbk \Gamma$. 
Let $C:=\ell^*$ and $J:=H^*\,(=\Bbbk \Gamma)$ be the dual objects. Then $C$ is a $J$-module coalgebra such that $C/CJ^+=\Bbbk$, and $C$ is a 
$J$-\emph{Galois co-extension} \cite{DR} over $\Bbbk$; this now means that the map $\alpha$ in \eqref{ECJ} is bijective. 
In addition, $J$ is smooth. 
But, if $\ell \ne \Bbbk$, there cannot exist any isomorphism as in \eqref{ECC}, since $J$ is pointed, but $C$ is not.
\end{rem}

\begin{rem}\label{Rcoext2}
As was referred to above, D\u{a}sc\u{a}lescu et al. \cite{DR} (see also \cite{Sch}, \cite{MD}) discusses Hopf-Galois co-extensions without the cocommutativity assumption.
\begin{fact}
We have the following.
\begin{itemize}
\item[(a)]
If $J$ is a smooth cocommutative Hopf algebra and $C$ is a cocommutative $J$-module coalgebra
such that the map $\alpha$ in \eqref{ECJ} is injective, then $C$ is a $J$-Galois co-extension over $C/CJ^+$. 
\item[(b)]
If, in addition, $C$ and $J$ is pointed, then $C$ trivializes in the sense that there is an isomorphism $C \xrightarrow{\simeq} C/CJ^+\otimes J$ 
as in \eqref{ECC}. 
\end{itemize}
\end{fact}
Here, (b) holds by Theorem \ref{TMain}, and (a) follows from (b) by base extension to $\bar{\Bbbk}$. The notion of Hopf-Galois co-extensions
and the above results (a) and (b) directly generalize to the super context. 
\end{rem}

Suppose that $C$ is a Hopf superalgebra, and $J$ is a Hopf sub-superalgebra of $C$. 
Then $J$ acts freely on $C$ by the right multiplication, so that
$C$ is a coalgebra in $\mathsf{SMod}_J$. Therefore, Theorem \ref{Tcosmash} can apply to these $C$ and $J$; cf.\! Example \ref{Example}. 

\begin{rem}
The conclusion of the theorem can also fail to hold under assumption (ii) alone, as is seen from the fact that there is a smooth pointed Hopf 
superalgebra $C$ over a field of positive characteristic, which includes a non-smooth Hopf sub-superalgebra $J$. Indeed, these cannot have an isomorphism as in \eqref{ECJ}. 
As an explicit example, let $C$ be the irreducible Hopf algebra $B(V)$
of Birkhoff-Witt type (see the paragraph following Definition \ref{Dproperty}), and choose as $J$, the Hopf subalgebra generated by $V\, (=B^1(V))$. Notice that $C$ is smooth, but $J$ is not if 
$\operatorname{char}\Bbbk>0$ and $V \ne 0$. 
\end{rem}

\subsection{A supplemental result}\label{subsec:suppl}  
Let $J$ be a Hopf superalgebra, and $C$ is a non-zero coalgebra in 
$\mathsf{SMod}_J$. 

\begin{lemma}[\textup{see \cite[Proposition 3.2]{M2}}]\label{Lunder}
The largest purely even sub-super-coalgebra $\underline{J}$ of $J$ \textup{(}see \eqref{EunderC}\textup{)} is a Hopf subalgebra, and 
$\underline{C}$ is a purely even coalgebra in $\mathsf{SMod}_{\underline{J}}$ with respect to the restricted $\underline{J}$-action.
\end{lemma}
\begin{proof}
In general, given super-coalgebras $D$ and $E$, we have
\begin{equation}\label{Etensunder}
\underline{D}\otimes \underline{E}=\underline{D\otimes E}.
\end{equation}
In fact, the inclusion $\subset$ is obvious. The opposite inclusion follows, since the inclusion
$\underline{D\otimes E}\subset D \otimes E$, composed with $\operatorname{id}_D\otimes \varepsilon$ and 
$\varepsilon\otimes \operatorname{id}_E$, maps into $\underline{D}$ and $\underline{E}$, respectively.

A super-coalgebra map $D \to E$ restricts to
a coalgebra map $\underline{D}\to \underline{E}$. This together with 
the equation \eqref{Etensunder} applied to relevant super-coalgebra maps prove the lemma. 

As a remark, the argument can be presented more systematically, stating that
$D\mapsto \underline{D}$ gives a symmetric monoidal functor from the category of
super-coalgebras to the category of ordinary coalgebras. 
\end{proof}

One sees that the quotient map $C\to C/CJ^+$ induces a coalgebra map $\underline{C}\to \underline{C/CJ^+}$, which in turn induces such a map
\begin{equation}\label{Eunderinduced}
\underline{C}/\underline{C}\, \underline{J}^+\to \underline{C/CJ^+}.
\end{equation}

\begin{prop}\label{Pcosres}
Assume that $C$ is $J$-co-smash.
We have the following.
\begin{itemize}
\item[(1)] $\underline{C}$ is $\underline{J}$-co-smash, and the coalgebra map \eqref{Eunderinduced} is an isomorphism.
\item[(2)] Assume that $J$ is smooth. Then any morphism $\underline{C}\to \underline{J}$ of coalgebras in $\mathsf{SMod}_{\underline{J}}$ extends to a morphism
$C\to J$ of coalgebras in $\mathsf{SMod}_J$. The
isomorphisms arising, as in \eqref{Ecmapsto}, from the two morphisms  
constitute the commutative diagram
\begin{equation}\label{Ecomdiag}
\begin{xy}
(0,6)   *++{C}  ="1",
(24,6)  *++{C/CJ^+\! \otimes J} ="2",
(0,-7) *++{\underline{C}} ="3",
(24,-7) *++{\underline{C}/\underline{C}\, \underline{J}^+\! \otimes \underline{J},} ="4",
{"1" \SelectTips{cm}{} \ar @{->}^{\hspace{-9mm}\simeq} "2"},
{"3" \SelectTips{cm}{} \ar @{^(->} "1"},
{"4" \SelectTips{cm}{} \ar @{->} "2"},
{"3" \SelectTips{cm}{} \ar @{->}^{\hspace{-9mm}\simeq} "4"}
\end{xy}
\end{equation}
where the vertical arrow on the right-hand side indicates the morphism which arises from \eqref{Eunderinduced}, first
composed with the inclusion $\underline{C/CJ^+}\hookrightarrow C/CJ^+$ and then 
tensored with the inclusion $\underline{J}\hookrightarrow J$. 
\end{itemize}
\end{prop}
\begin{proof}
(1)\ 
If $C \to J$ is a morphism of coalgebras in $\mathsf{SMod}_J$, then it restricts to a morphism
$\underline{C} \to \underline{J}$ of purely even coalgebras in $\mathsf{SMod}_{\underline{J}}$, whence $\underline{C}$ is $\underline{J}$-co-smash. One sees that the two morphisms constitute a commutative diagram such as \eqref{Ecomdiag}. 
Underline the upper isomorphism and use \eqref{Etensunder}. Then there
arises the commutative diagram
\begin{equation*}
\begin{xy}
(0,7)   *++{\underline{C}}  ="1",
(24,7)  *++{\underline{C/CJ^+}\! \otimes \underline{J}} ="2",
(0,-7) *++{\underline{C}} ="3",
(24,-7) *++{\underline{C}/\underline{C}\, \underline{J}^+\! \otimes \underline{J},} ="4",
{"1" \SelectTips{cm}{} \ar @{->}^{\hspace{-9mm}\simeq} "2"},
{"3" \SelectTips{cm}{} \ar @{->}^{\operatorname{id}_{\underline{C}}} "1"},
{"4" \SelectTips{cm}{} \ar @{->} "2"},
{"3" \SelectTips{cm}{} \ar @{->}^{\hspace{-9mm}\simeq} "4"}
\end{xy}
\end{equation*}
where the vertical arrow on the right-hand side indicates the morphism \eqref{Eunderinduced}
tensored with the identity map $\operatorname{id}_{\underline{J}}$. 
This shows that the morphism is an isomorphism,
completing the proof of (1). 

(2)\ 
Assume that $J$ is smooth. Set $D:=C/CJ^+$.
Choose a morphism $C \to J$ of coalgebras in $\mathsf{SMod}_J$. 
As was seen above, it gives rise to a commutative diagram such as \eqref{Ecomdiag}. 
The two horizontal isomorphisms and the established isomorphism \eqref{Eunderinduced} allow us to identify so that 
\[
C=D \otimes J,\quad \underline{C}=\underline{D} \otimes \underline{J}.
\]
It remains to prove that given a morphism $\gamma : (\underline{C}=)\, \underline{D} \otimes \underline{J}\to \underline{J}$ of
coalgebras in $\mathsf{SMod}_{\underline{J}}$, it extends to a morphism $(C=)\, D \otimes J\to J$ of coalgebras in $\mathsf{SMod}_J$. 

The map $\gamma$ is the $\underline{J}$-linear extension
\[
\underline{D} \otimes \underline{J}\xrightarrow{\gamma'\otimes \operatorname{id}_{\underline{J}}}\underline{J}\otimes \underline{J}\xrightarrow{\mathrm{product}}\underline{J}, 
\]
of its restriction $\gamma':=\gamma|_{\underline{D}} : \underline{D} \to \underline{J}$ to
the sub-coalgebra $\underline{D}\, (=\underline{D}\otimes \Bbbk)$ of $\underline{D} \otimes \underline{J}$. Since $\operatorname{Corad}D \subset 
\underline{D}$, the smoothness of $J$ shows that the map $\gamma'$, composed
with the inclusion $\underline{J}\hookrightarrow J$, extends to some super-coalgebra map $\gamma'' :
D\to J$. One sees that the $J$-linear extension
\[
D\otimes J \xrightarrow{\gamma''\otimes \operatorname{id}_J} J\otimes J\xrightarrow{\mathrm{product}}J
\]
of $\gamma''$ gives a desired extension of $\gamma$. 
\end{proof}

Let us be in the situation of Main Theorem \ref{TMain}, and assume (i) and (ii) given there. 
We obtain from $\mathfrak{G}$ and $\mathfrak{X}$, an ordinary formal group $\mathfrak{G}_{\rd}$ and a formal scheme
$\mathfrak{X}_{\rd}$, by restricting their source to the category of commutative algebras. 
The theorem and Lemma \ref{LX/G} applied in the ordinary (non-super) situation tells us:
\emph{$\mathfrak{G}_{\rd}$ acts on $\mathfrak{X}_{\rd}$ so that we have a formal scheme $\mathfrak{X}_{\rd}/\mathfrak{G}_{\rd}$
characterized by the obvious equalizer diagram 
\[
\mathfrak{X}_{\rd}\times \mathfrak{G}_{\rd}\rightrightarrows \mathfrak{X}_{\rd}\to \mathfrak{X}_{\rd}/\mathfrak{G}_{\rd}
\]
of formal schemes, and there exists a $\mathfrak{G}_{\rd}$-equivariant isomorphism of formal schemes
\begin{equation}\label{EXGrd}
\mathfrak{X}_{\rd}\xrightarrow{\simeq}
\mathfrak{X}_{\rd}/\mathfrak{G}_{\rd}\times \mathfrak{G}_{\rd}
\end{equation}
which is compatible with the natural morphisms to $\mathfrak{X}_{\rd}\times \mathfrak{G}_{\rd}$.}

Proposition \ref{Pcosres} shows the following.

\begin{prop}\label{Pmotiv2}
We have $\mathfrak{X}_{\rd}/\mathfrak{G}_{\rd}=(\mathfrak{X}/\mathfrak{G})_{\rd}$, and 
an isomorphism $\mathfrak{X}\xrightarrow{\simeq}
\mathfrak{X}/\mathfrak{G}\times \mathfrak{G}$ as in \eqref{EXG} can be chosen so that it induces, by $(\ )_{\rd}$, an arbitrary isomorphism  
as in \eqref{EXGrd}.
\end{prop}

The second half of the proposition can be expressed so that given a global trivialization of $\mathfrak{X}_{\rd}$, there exists a global trivialization of $\mathfrak{X}$ which reduces to the given one.

\begin{rem}\label{Rfin}
Recall from Section \ref{subsec:motiv} that this paper is motivated by the recent article \cite{M4} which discusses super principal bundles.
A super principal bundle $X$ (over a supermanifold $B$) is said to have the \emph{trivialization lifting property}, 
if given a local trivialization of the associated ordinary principal bundle $X_{\rd}$ (over the manifold $B_{\rd}$ associated with $B$), there
exists a local trivialization of $X$ which reduces to the given one; see \cite[Definition 4.5]{M4}.
It is an infinitesimal analogue of the property that is shown by Proposition \ref{Pmotiv2}.
\end{rem}


\vspace{5mm}

\noindent
\textbf{Funding}\quad
The second-named author is supported by Japan Society for Promotion of Science, KAKENHI, Grant Numbers 23K03027.


%
%

\vspace{3mm}

\newpage

\noindent
{\textbf{Declaration}}\quad
During the preparation of this manuscript, the authors used Gemini (Google) solely to improve the English language. All mathematical arguments, proofs, and conclusions were conceived and verified entirely by the authors, who take full responsibility for the content of the publication.


\end{document}